\documentclass[11pt]{amsart}
\usepackage{lmodern}
\usepackage{amsmath,amssymb,amsthm,mathtools}
\usepackage{hyperref}
\allowdisplaybreaks[2]

\numberwithin{equation}{section}

\newtheorem{theorem}{Theorem}[section]
\newtheorem{proposition}[theorem]{Proposition}
\newtheorem{lemma}[theorem]{Lemma}
\newtheorem{corollary}[theorem]{Corollary}

\theoremstyle{definition}
\newtheorem{example}[theorem]{Example}
\newtheorem{remark}[theorem]{Remark}

\newcommand{\D}{\mathbb D}
\newcommand{\T}{\mathbb T}
\newcommand{\C}{\mathbb C}
\newcommand{\Htwo}{H^2}
\newcommand{\Hinf}{H^\infty}
\newcommand{\Hb}[1]{\mathcal H(#1)}

\renewcommand{\Re}{\operatorname{Re}}
\newcommand{\Ran}{\operatorname{Ran}}
\newcommand{\Ker}{\operatorname{ker}}
 \newcommand{\Span}{\operatorname{span}}

\newcommand{\Pm}[1]{\mathcal P[#1]}
\newcommand{\PP}{\mathcal P}

\newcommand{\dm}{\,dm}
\newcommand{\yu}{\mathfrak{y}}
\newcommand{\Yu}{\mathfrak{Y}}
\newcommand{\krep}{\mathbf{k}}

\title{Decompositions results for a class of de Branges--Rovnyak spaces}
\author{Dan Timotin}
\address{Simion Stoilow Institute of Mathematics of the Romanian Academy, Calea Grivitei 21, Bucharest, Romania}

 \email{dan.timotin@imar.ro}
 
 \author{Hexin Zhang}
 \address{Department of Mathematics, Hebei Normal University, Shijiazhuang 050024, P.R. China, and Simion Stoilow Institute of Mathematics of the Romanian Academy, Calea Grivitei 21, Bucharest, Romania}
 \email{corehebtu@126.com}
 
\date{}

\begin{document}
\begin{abstract}
	We obtain orthogonal decompositions of de Branges--Rovnyak spaces corresponding to Schur functions that extend analytically in a neighborhood of the closed unit disk. They generalize previous results where the Schur function is rational. As in those papers, the case when the Schur function is composed with an inner function is also considered.
\end{abstract}

\maketitle

\section{Introduction}

De Branges--Rovnyak spaces form a class of Hilbert spaces of functions on the open unit disk $\D$ that have received much attention during the last decades. 
Let us call \emph{Schur functions} the analytic functions on $ \D $ which are bounded by~1 therein; in other words, a Schur function is an element in the unit ball of $ H^\infty $. If $ b $ is a Schur function,  the \emph{de Branges--Rovnyak} space $ \Hb{b} $ is the Hilbert space of analytic functions on the unit disc $ \D $ with reproducing kernel $ \frac{1-b(z)\overline{b(w)}}{1-z\bar w}$. $ \Hb{b} $ is contractively included in $ H^2 $, usually with a different norm. It is generally not simple to determine its elements, and that is why more detailed descriptions of this space are useful.

In particular, starting with~\cite{CR} and continuing in \cite{FHR, FHR2, LMN, NSS}, one knows various descriptions of $ \Hb{b} $ in case $ b $ is a  rational function. The main purpose of the current paper is to obtain a similar description, somehow more detailed, for the case when $ b $ is not inner and extends analytically in a neighborhood of the unit disc. We will state here in short the decomposition we obtain; precise definitions and details will be given later. 

First, we show that the assumptions imply that $b$ is \emph{nonextreme}, that is, $ \int_{\T} \log (1-|b|)\, dm>-\infty $. Consequently there exists an outer function $ a $, which can also be extended analytically in a neighborhood of $ \D $, and such that $ |a|^2+|b|^2=1 $ on $ \T $.

Further, it follows that $ b(z)-1  $ has a finite number $ N $ of zeros on the unit circle; these have to be among the $ M $ zeros of $ a $ on $ \T $. One determines then explicitly $ N $ orthogonal functions $ q_j $ and an $(M-N )$-dimensional subspace $ \yu $ of  functions in  $ H^2 $, such that  in $ \Hb{b} $  we have the orthogonal decomposition
\begin{equation}\label{eq:scalar deco shorthand formula}
\Hb{b} =aH^2\oplus (1-b)\yu \oplus \Span\{q_j\}.
\end{equation}  
 This decomposition is given in detail in Theorem~\ref{thm:main}.

With a little bit of supplementary work, one may obtain a more general decomposition, namely for the space $ \Hb{b\circ I} $, where $ I $ is an arbitrary nonconstant inner function. This decomposition is given in Theorem~\ref{thm:main with inner}, and it essentially implies composing everything with $ I $. Thus we define, as customary, $ K_I:=H^2\ominus IH^2 $ to be the so-called model space associated to the inner function~$ I $, and we denote by $ \Yu $ the space spanned by the products $ (y\circ I)k $, where $ y\in\yu $ and $ k\in K_I $. Then
\begin{equation}\label{eq:deco shorthand formula}
 \begin{split}
 \Hb{b\circ I} =(a\circ I)H^2\oplus \left((1-b\circ I)\Yu\right)
  \oplus \Span\{(q_j\circ I) K_I\}.
 \end{split}
  \end{equation}
  
  The method of proof, inspired by~\cite{LMN}, makes use of the Clark representation of de Branges--Rovnyak spaces, which dates back to the foundational book~\cite{Sabook} of Sarason.

 The plan of the paper is the following. After a preliminary section of notations and basic assumptions, we will obtain in Section~\ref{se.preilm results} some properties of those Schur functions that can be extended to a neighborhood of $ \D $. Section~\ref{se:main} contains the main result, Theorem~\ref{thm:main}, while Section~\ref{se:extension to I}
 discusses the effect of composition by~$ I $.  Examples and relation to previous work are presented in Section~\ref{se:examples}. 
 
 Finally, note that the whole development, including the main decomposition result, are based on the zeros of the function $ b(z)-1 $. An analogous strategy can be applied starting from the zeros of $ b(z)-w $, where $ w $ is an arbitrary point on the unit circle; this is explained in the last section of the paper.

\section{Notations and basic assumptions}

We denote by $H^2$  the usual Hardy--Hilbert space on the unit disc, considered either as a space of analytic functions on $ \D $ or (taking boundary values) as a subspace of $ L^2(\T, m) $, where
 $m$ is normalized Lebesgue measure on $\T$. We also denote by
\[
P(z,\zeta)=\frac{1-|z|^2}{|\zeta-z|^2},\qquad
\Pm{\nu}(z)=\int_{\T}P(z,\zeta)\,d\nu(\zeta)
\]
the Poisson kernel and the Poisson integral of a finite measure $\nu$.
For $f\in L^1(m)$ we write $\mathcal P f=\Pm{fm}$. 
If $f\in L^2$, then the projection $P_+f$ onto $H^2$ is equal to the Cauchy transform:
\begin{equation}\label{eq:P+Cauchy}
	(P_+f)(z)=\int_\T\frac{f(\zeta)}{1-\bar\zeta z}\, dm(\zeta).
\end{equation}
 If $h\in L^\infty(\T)$,
$T_hf=P_+(hf)$ is the Toeplitz operator on $\Htwo$.

If $b$ is a Schur function and $w\in\T$, then it is easy to see that the function $\frac{w+b(z)}{w-b(z)}$ has positive real part. The \emph{Aleksandrov--Clark}
measure $\mu^b_w$ at the parameter $w$ is then uniquely determined by the relation
\begin{equation}\label{eq:Clark}
	\Re\frac{w+b(z)}{w-b(z)}
	=\int_\T\frac{1-|z|^2}{|\zeta-z|^2}\,d\mu^b_w(\zeta).
\end{equation}

If $b$ is a Schur function, the \emph{de Branges--Rovnyak space} $\Hb{b}$ is the Hilbert space with reproducing kernel 
\begin{equation}\label{eq:krep}
	\krep^b_w(z):=
	\frac{1-b(z)\overline{b(w)}}{1-z\bar w}.
\end{equation}
We denote $\oplus_{b}$  orthogonality in the norm of this space. The basic reference for these spaces is the monograph~\cite{FM}.
They are spaces of functions contractively included in $H^2$. A general reference for some properties of reproducing kernel Hilbert spaces that we use is~\cite{Ar}.

An essential fact for this paper is that Clark measures yield a representation of de Branges--Rovnyak spaces.
For a finite positive measure $\mu$, let $H^2(\mu)$ denote the
closure of analytic polynomials in $L^2(\mu)$.  Then the Clark transform
\begin{equation}\label{eq:V original}
	(V_{b} f)(z)=(1-{b}(z))\int_\T\frac{f(\zeta)}{1-\bar\zeta z}
	\,d\mu_{b}(\zeta)
\end{equation}
is unitary from $H^2(\mu_{b})$ onto $\Hb{{b}}$~\cite[III]{Sabook}; see also~\cite{CMR}.

The theory of de Branges--Rovnyak spaces splits into two directions, according to whether $b$ is or not an extreme element of the unit ball of $H^\infty$. 
The De Leeuw--Rudin Theorem~\cite{DR} states that $b$ is nonextreme if and only if $\int_\T \log (1-|b|^2 )\, dm>-\infty$; this is the class that will interest us.
In this case the \emph{Pythagorean mate} of $ b $ is the unique outer function 
defined by
\[
|a|^2+|b|^2=1\quad m\text{-a.e. on }\T,
\qquad a(0)>0.
\]
Put
\begin{equation}\label{eq:F}
	F=\frac{a}{1-b}.
\end{equation}
The function $F$ is then outer and belongs to $\Htwo$; moreover, the Clark measure of $b$ at the parameter 1 has the form
\begin{equation}\label{eq:general decomposition with |F|^2}
\mu_1^b=|F|^2m+s,
\end{equation}
where $ s $ is singular with respect to Lebesgue measure~\cite[IV]{Sabook}.

\section{Functions analytic on a neighborhood of $\overline{\D}$}\label{se.preilm results}

We will be interested in non-inner Schur functions that  can be analytically extended on a neighborhood of the closed unit circle. 
In this section we investigate some of their properties.  We start with a simple lemma.

\begin{lemma}\label{le:zeros 1-b simple}
	If $b$ is a nonconstant Schur function which is analytic in a neighborhood of $\D$, then all zeros of $1-b$ on $\overline{\D}$  lie on $\T$ and are simple.
\end{lemma}

\begin{proof}
 As $1-b$ is analytic in a neighborhood of
	$\overline{\D}$ and not identically zero, $1-b$ has a finite number of zeros $\zeta_1, \dots, \zeta_{N}$.	
	By the Julia--Carath\'eodory theorem, for each $j=1, \dots, N$,
	$
	\zeta_j b'(\zeta_j)>0
	$.
	Therefore each zero of $1-b$ on $\T$ is simple. On the other hand, if $b$ is nonconstant, then it cannot take the value 1 inside $\D$.
\end{proof}

The next proposition says more about the structure of the considered functions.

\begin{proposition}\label{prop:mate}
Suppose $b$ be a non-inner Schur function which is analytic in a neighborhood of
	$\overline{\D}$. Then:
	\begin{itemize}
		\item[(i)] $b$ is nonextreme.
		
		\item [(ii)] If 	$a$ is its Pythagorean mate, and $F=\frac{a}{1-b}$ (as in~\eqref{eq:F}),  then we have
		\begin{equation}\label{eq:factor}
			F=pg,\qquad
			p(z)=\prod_{\ell=1}^{d}(z-\nu_\ell),
		\end{equation}
		where $\nu_1, \dots, \nu_d\in \T$, not necessarily distinct, and $g, g^{-1}$ are analytic in a neighborhood of $\overline{\D}$. 
		
	\end{itemize}

\end{proposition}

\begin{proof}
	Since $b$ extends analytically past $\T$, the function
	\begin{equation}\label{eq:def rho}
		\rho(e^{it})=
		1-|b(e^{it})|^2
	\end{equation}
	is real analytic on $\T$. It is nonnegative and not identically zero:
	otherwise $b$ would be inner. Hence it has only finitely many zeros $\mu_j$,
	and every zero has even order, say $2m_j$. It follows easily that $\log(1-|b(e^{it})|)$ is integrable, whence $b$ is nonextreme.	
	
	Set then
	\[
	a_1(z)=\prod_{j=1}^s(z-\mu_j)^{m_j},
	\qquad
	v(\zeta)=\frac{\rho(\zeta)}{|a_1(\zeta)|^2} \quad \text{for }
\zeta\in\T, \quad \zeta\not=\mu_j.
	\]
The singularities in the quotient defining $v$ are
	removable, and so $v$ extends to a strictly positive real-analytic
	function on $\T$, whence $\log v$ is real analytic.
	Therefore, if we write
	\[
	\log v(e^{it})=\sum_{n\in\mathbb Z}c_ne^{int},
	\qquad c_{-n}=\overline{c_n},
	\]
	the Fourier coefficients $c_n$ decay exponentially~\cite[Ex. I.4.4]{Ka}. So for some $R>1$ we may  define the analytic zero-free function in $|z|<R$ 
	\begin{equation}\label{eq:h_0}
		h_0(z)=\exp\!\left(\frac{c_0}{2}
		+\sum_{n=1}^\infty c_nz^n\right)
	\end{equation}
	On $\T$ we have
	\[
	\log |h_0(e^{it})|^2
	=c_0+2\operatorname{Re}\sum_{n=1}^\infty c_ne^{int}
	=\log v(e^{it}),
	\]
	and consequently $|h_0|^2=v$. It follows that
	\[
	a_0(z):=a_1(z)h_0(z)
	\]
	is analytic in $|z|<R$ and satisfies
	\begin{equation}\label{eq:a_0 mate}
		|a_0(\zeta)|^2=|a_1(\zeta)|^2v(\zeta)
		=1-|b(\zeta)|^2 \qquad(\zeta\in\T).
	\end{equation}

	Every factor $z-\mu_j$ is outer in $H^\infty$, and $h_0$ is outer
	because it is analytic and zero-free on a neighborhood of
	$\overline{\D}$. Thus $a_0$ is outer, and~\eqref{eq:a_0 mate} implies that it is the mate of $b$, up to a unimodular factor. Then, with $h$  a unimodular
	multiple of $h_0$,  we have
	\begin{equation}\label{eq:about a and h}
		a=a_1h
	\end{equation}
	with $h, h^{-1}\in H^\infty$.
	
	Since the zeros of $ 1-b $ on $ \T $ are also zeros of $a_1$ by~\eqref{eq:about a and h}, we can write $a_1(z)=\prod_{j=1}^{N}(z-\zeta_j)p(z)$ for some polynomial $p$.  We have  
	\[
	1-b(z)=\prod_{j=1}^{N}(z-\zeta_j)q(z),
	\]
	where $q, q^{-1}$ are holomorphic near $\overline{\D}$. Therefore
	\[
	F(z)=p(z)\frac{h(z)}{q(z)} ,
	\]
	which proves~\eqref{eq:factor}, after denoting 
	\begin{equation}\label{eq:definition of g}
		g(z)= \frac{h(z)}{q(z)}. \qedhere
	\end{equation}
\end{proof}

The second result refers to the structure of the Aleksandrov--Clark measure at the parameter~$ w=1 $.

\begin{proposition}\label{prop:Clark}
	Suppose $b$ is a non-inner Schur function which extends holomorphically
	to a neighborhood of $\overline{\D}$. Let
	$\zeta_1,\ldots,\zeta_{N}$ be all the points of $\T$ at which
	$b(\zeta_j)=1$. Then, if $F$ is defined by~\eqref{eq:F}, then
	\begin{equation}\label{eq:decomposition}
		d\mu_b(\zeta)
		=|F|^2\,dm(\zeta)
		+\sum_{j=1}^{N}c_j \,d\delta_{\zeta_j}(\zeta).
	\end{equation}
	where 
	$c_j=1/(\zeta_j b'(\zeta_j))>0$.
\end{proposition}

	Note that, according to~\eqref{eq:general decomposition with |F|^2}, we have only to identify the singular part of $ \mu_b $. Also,  let us remark that we may have $ N=0 $, in which case the measure $ \mu_b $ is absolutely continuous.

\begin{proof}

	Since $b$ extends holomorphically across $\T$, the function $\frac{1+b(z)}{1-b(z)}$
	extends meromorphically across $\T$. Its possible poles on $\T$ are
	precisely the points $\zeta_j$, $j=1, \dots, N$, and, as noted above,
	$
	\zeta_j b'(\zeta_j)>0
	$.
	Define
	\begin{equation}\label{eq:def of c_j}
		c_{j}:=\frac{1}{\zeta_j b'(\zeta_j)}>0.
	\end{equation}

	A calculation of residues gives
	\[
	\operatorname*{Res}_{z=\zeta_j}\frac{1+b(z)}{1-b(z)}
	=-\frac{2}{b'(\zeta_j)}
	=-2c_{j}\zeta_j,
	\qquad
	\operatorname*{Res}_{z=\zeta_j}
	\frac{\zeta_j+z}{\zeta_j-z}=-2\zeta_j.
	\]
	Consequently,
	\begin{equation}\label{eq:G}
		G(z):=\frac{1+b(z)}{1-b(z)}-\sum_{j=1}^{N}c_{j}
		\frac{\zeta_j+z}{\zeta_j-z}
	\end{equation}
	has removable singularities at the points $\zeta_j$. Since $1-b$ has no
	zeros in $\D$ and the other boundary zeros have all been removed,
	$G$ is holomorphic on a neighborhood of $\overline{\D}$.
	
	The real part of $G$ is therefore harmonic on a neighborhood of the
	closed disk, so
	\[
	\Re G(z)
	=\int_{\T}P(z,\zeta)\Re G(\zeta)\dm(\zeta).
	\]
	Moreover,
	\[
	\Re \frac{\zeta_j+z}{\zeta_j-z}=P(z,\zeta_j).
	\]
	Taking real parts in \eqref{eq:G} yields
	\[
	\Re\frac{1+b(z)}{1-b(z)}
	=\int_{\T}P(z,\zeta)\Re G(\zeta)\dm(\zeta)
	+\sum_{j=1}^{N}c_{j}P(z,\zeta_j).
	\]
	Comparing this with \eqref{eq:Clark} for $w=1$, uniqueness of the Poisson
	representation of a finite measure implies
	\begin{equation}\label{eq:measure}
		d\mu_b=(\Re G)\,dm
		+\sum_{j=1}^{N}c_{j}\,d\delta_{\zeta_j}.
	\end{equation}
	
	A comparison with~\eqref{eq:general decomposition with |F|^2} shows that $ \Re G=|F|^2 $ and $ s=\sum_{j=1}^{N}c_{j}\,d\delta_{\zeta_j} $, proving the proposition.
\end{proof}

\begin{remark}\label{re:counting zeros}
	If $ M $ denotes the number of zeros of $ a $ on $ \T $ (counting multiplicities), then 
	\begin{equation}\label{eq:counting zeros}
		M=d+N.
	\end{equation}
	Indeed, according to~\eqref{eq:factor}  $ d $ is the number of zeros of $ F $ on $ \T $ counting multiplicities. This is obtained by substracting from $ M $ the $ N $ simple zeros of $ 1-b $.
\end{remark}

\begin{corollary}\label{co:first deco H^2}
		Suppose $b$ is a noninner Schur function that extends analytically in a neighborhood of $\D$. Then
	\begin{equation}\label{eq:H2mu}
		H^2(\mu_{b})=H^2(|F|^2\,dm)
		\oplus\bigoplus_{j=1}^{N}L^2(c_jd\delta_{\zeta_j}).
	\end{equation}
	
\end{corollary}

\begin{proof}
From~\eqref{eq:decomposition} it is clear that
\[
L^2(\mu_{b})=L^2(|F|^2\,dm)
\oplus\bigoplus_{j=1}^{N}L^2(c_jd\delta_{\zeta_j}).
\]

Suppose $f$ is orthogonal to the polynomials in $L^2(\mu_{b})$.
The complex measure $\bar f\,\mu_{b}$ annihilates all analytic
polynomials, so the
F. and M. Riesz theorem says that it is absolutely continuous with
respect to $m$. Hence $f=0$ on each singular part and the remaining
condition is exactly orthogonality to analytic polynomials in
$L^2(|F|^2m)$. Taking orthogonal complements in $L^2(\mu_{b})$
proves \eqref{eq:H2mu}.
	\end{proof}


\section{The main result}\label{se:main}

We will obtain in this section our main decomposition result. We start
by transfering the decomposition~\eqref{eq:H2mu} through the unitary operator $V_{b}$ defined in~\eqref{eq:V original}; this will give us a coarser orthogonal decomposition of the space $\Hb{{b}}$.

\begin{lemma}\label{lem:split}
If $b$ is a noninner Schur function that extends analytically in a neighborhood of $\D$, then
\begin{equation}\label{eq:first deco H(b)}
	\Hb{b}= (1-{b})T_{\overline{F}}\Htwo\oplus \bigoplus_{j=1}^{N} \C q_j, 
\end{equation}
	where
\begin{equation}\label{eq:def of q_j}
	q_j(z)=\frac{1-b(z)}{\zeta_j-z}.
\end{equation}
\end{lemma}
\begin{proof}

Since $F$ is outer in $\Htwo$, multiplication
	by $F$ extends to a unitary operator
	$H^2(|F|^2m)\to\Htwo$; therefore $V_{b}H^2(|F|^2m)=V_{b}((1/F)H^2)$. If 
	$h\in\Htwo$, we have
	\begin{equation}\label{eq:formula for W}
			\begin{split}
			V_{b}(h/F)&=(1-{b})
			\int_\T\frac{(h/F)(\zeta)}
			{1-\bar\zeta z}|F(\zeta)|^2\,dm(\zeta)\\
			&	=(1-{b})\int_\T \frac{\overline{F}h}{1-\bar\zeta z}\, dm(\zeta)
			=(1-{b})\,T_{\overline{F}}h(z),
		\end{split}
	\end{equation}
	where for the last equality we have used~\eqref{eq:P+Cauchy}. Therefore
	\begin{equation}\label{eq:ac}
			V_{b}H^2(|F|^2m)
		=(1-{b})T_{\overline{F}}\Htwo.
	\end{equation}
	
	As for the singular part, consider $f\equiv1$ as generating $L^2(c_j\delta_{\zeta_j})$; we have then
	\[
	V_b(f)(z)=(1-b(z))\int_\T \frac{c_j}{1-\overline{\zeta}z}\, d\delta_{\zeta_j}(\zeta)=c_j\frac{1-b(z)}{1-\overline{\zeta}_jz}
	\]
	which is a multiple of $q_j$. We have prefered to define $q_j $
by~\eqref{eq:def of q_j} to make apparent that, $\zeta_j$ being a zero of $1-b$, the denominator factor cancels.	
Using~\eqref{eq:H2mu} ends then the proof of the lemma.
\end{proof}

In the sequel we will refine the decomposition in Lemma~\ref{lem:split}, by means of a more concrete description of the space in the first summand of~\eqref{eq:first deco H(b)}.  

We start with a result concerning kernels of Toeplitz operators. Here $b$ is, as above, a noninner Schur function that extends analytically in a neighborhood of $\D$.

\begin{lemma}\label{lem:Toeplitz}
	Let $F=pg$ be as in \eqref{eq:factor}.
	Then $T_{F/\overline{F}}$ is bounded below, and
	\begin{equation}\label{eq:kernel}
		\Ker T_{\overline{F}/F}=g\PP_{d-1}.
	\end{equation}
	where we denote by $\PP_{d-1}$ the vector space of the polynomials of degree at most $d-1$.
	Moreover,
	\begin{equation}\label{eq:intertwine}
		T_{\overline{F}}T_{F/\overline{F}}=T_{F}.
	\end{equation}
\end{lemma}
\begin{proof}
	For $|z|=1$, every factor $z-\nu_\ell$ of $p$ satisfies
	$(z-\nu_\ell)/\overline{(z-\nu_\ell)}=-\nu_\ell z$.
	It follows that $p/\bar p=\gamma z^d$ on $\T$ for some
	$|\gamma|=1$. Then it follows from~\eqref{eq:factor} that
	\begin{equation}\label{eq:old equalities}
		\begin{split}
				T_{F/\overline{F}}
			&=\gamma\,T_{1/\overline{g}}\,T_{z^d}\,T_{g},\\
			T_{\overline{F}/F}
			&=\bar\gamma\,T_{\overline{g}}\,T_{\overline{z^d}}\,T_{1/g}.
		\end{split}
		\end{equation}	
	Both $T_{1/\overline{g}}$ and $T_{g}$ are invertible; multiplication by
	$z^d$ is an isometry. The first equation in~\eqref{eq:old equalities} implies that $T_{F/\overline{F}}$ is bounded below; in particular, it has closed range.
	Since $T_{\overline{g}}$ is invertible and
	$\Ker T_{\overline{z^d}}=\PP_{d-1}$, the second factorization proves
	\eqref{eq:kernel}.

	Finally \eqref{eq:intertwine} follows from the
	Toeplitz product identity when the left factor is coanalytic.
\end{proof}

Since $ F $ is outer, $ T_F $ has dense range and therefore $ T_{\bar F}=T_F^*$ is injective; on the other hand, since $ g,g^{-1}\in H^\infty  $, $ T_g $ is invertible. Therefore $ \yu= T_{\bar F} T_g\PP_{d-1}$ is a $ d $-dimensional subspace of $ H^2 $. It is actually a subspace of $H^\infty$: since $g$ and $F$, can be analytically extended in a neighborhood of $\overline{D}$, the Fourier coefficients of $\overline{F}gp$ decrease exponentially for any polynomial $p$, whence $  P_+ \overline{F}gp$ can also be analytically extended in a neighborhood of $\overline{D}$.
If $b$ is rational, $\yu$ consists of rational functions.

We may now obtain the main result of the paper, which yields a decomposition of the space $\Hb{b}$.

\begin{theorem}\label{thm:main}
	Suppose $b$ is a noninner Schur function that can be analytically extended to a neighborhood of the unit disc. If $q_j$ is defined by~\eqref{eq:def of q_j}, and
	\begin{equation}\label{eq:yu}
		\yu:= T_{\bar F} T_g\PP_{d-1},
	\end{equation}
	then
	\begin{equation}\label{eq:main}
		\Hb{b}=a\Htwo
		\oplus_b	(1-b)\yu
		\oplus_b
		\bigoplus_{j=1}^{N}(\C q_j ).
	\end{equation}
	The three main summands are pairwise
	orthogonal in $\Hb{b}$, and the $N$ terms in the third summand are mutually
	orthogonal.  
	
	Moreover, if $f\in H^2$, then 
	\begin{equation}\label{eq:norm for aH2}
		\|af\|_{\Hb{b}}= \|T_{F/\overline{F}}f\|_2.
	\end{equation}

\end{theorem}

\begin{proof}
Lemma~\ref{lem:split} reduces the proof to an orthogonal decomposition
	of the  summand
	$(1-b)T_{\overline{F}}\Htwo$ in~\eqref{eq:first deco H(b)}.
	Since $T_{F/\overline{F}}$ has closed range by Lemma~\ref{lem:Toeplitz}, we have
	\begin{equation}\label{eq:orthH2}
		\Htwo=\Ran T_{F/\overline{F}}\oplus\Ker T_{\overline{F}/F}.
	\end{equation}
	As noted in the proof of Lemma~\ref{lem:split}, division by $F$ is a unitary operator from $H^2$ onto $H^2(|F|^2dm)$. By~\eqref{eq:ac}, further composing it with $V_b$ yields a unitary operator $W:H^2\to (1-{b})T_{\overline{F}}\Htwo\subset \Hb{b}$, which, according to~\eqref{eq:formula for W}, is given by $Wf=(1-{b})T_{\overline{F}}f$.
	
	Therefore $W$ transfers the decomposition~\eqref{eq:orthH2} into an orthogonal decomposition of 	$(1-b)T_{\overline{F}}\Htwo$. 
	If $f\in H^2$, then 
	 \[
	 WT_{F/\overline{F}}f= (1-{b})T_{\overline{F}}T_{F/\overline{F}}f=(1-b)T_F f=af.
	 \]
	This proves~\eqref{eq:norm for aH2}, as well as the relation $ 	W(\Ran T_{F/\overline{F}})=aH^2$, yielding the first summand in~\eqref{eq:main}.

	The second summand is, by Lemma~\ref{lem:Toeplitz}
	\[
	W(\Ker T_{\overline{F}/F})=(1-b)T_{\overline{F}}T_g\PP_{d-1}=(1-b)\yu.
	\]

	Combining these two pieces with ~\eqref{eq:first deco H(b)} yields \eqref{eq:main}. 
\end{proof}

\section{Extension to more general Schur functions}\label{se:extension to I}

Fix now a nonconstant inner function $I$. It is possible to extend the results above to the case when we replace the Schur function $b$ by $b\circ I$. A central role is played by the \emph{model space} associated to $I$, defined by 
$
K_I=\Htwo\ominus I\Htwo$. 

First, as stated in~\cite[Proposition 3.1]{STZ} (see also~\cite{Cow}) one can define a unitary operator $
U:H^2\otimes K_I\to H^2
$, first
on simple tensors $ f\otimes h $  by
$
U(f\otimes h)(z)=(f\circ I) h,
$
and then extending it to the whole of $ H^2\otimes K_I $.

The next lemma shows that for any Schur function $b$ there exists an unitary operator analogous to $U$ coresponding to $\Hb{b}$ instead of $H^2$. The proof below is standard in the context of reproducing kernel Hilbert spaces~\cite{Ar}.

\begin{lemma}\label{le:tensor for H(b)}
	Suppose that $b$ is a Schur function and $I$ is a nonconstant inner function. The map $V$ defined on simple tensors by
	\[
	V(f\otimes h)=(f\circ I)h
	\]
	extends to a unitary operator $V:\Hb{b}\otimes K_I\to \Hb{b\circ I}$.
\end{lemma}

\begin{proof}
As defined by~\eqref{eq:krep}, $\krep^b_w$, $\krep_w^I$ and $\krep_w^{b\circ I}$ denote the reproducing kernels of $\Hb{b}$, $K_I$
 and $\Hb{b\circ I}$ respectively. We have then
 \[
 \krep_w^{b\circ I}(z) = \krep^b_{I(w)}(I(z)) \krep^I_w(z),
 \]
whence it follows easily that the operator $J$, defined on the reproducing kernels of $\Hb{b\circ I}$ by
\[
J \krep_w^{b\circ I}=\krep^b_{I(w)}\otimes  \krep^I_w
\]	
preserves the inner products between reproducing kernels, and therefore can be extended to an isometry $J:\Hb{b\circ I}\to \Hb{b}\otimes K_I$.

For $f\in\Hb{b}$, $h\in K_i$ and $w\in\D$, we have
\[
\begin{split}
	\langle J^*(f\otimes h), \krep_w^{b\circ I} \rangle&=
	\langle f\otimes h, J \krep_w^{b\circ I} \rangle
	= \langle  f\otimes h , \krep^b_{I(w)}\otimes  \krep^I_w\rangle\\
&	=\langle f,   \krep^b_{I(w)}\rangle_{\Hb{b}} \langle h, k^I_w \rangle_{K_I}= f(I(w))h(w).
\end{split}
\]
So $V=J^*$ is a coisometry. To show that it is unitary, consider the contractive embeddings $\iota_b:\Hb{b}\to H^2$ and $\iota_{b\circ I}:\Hb{b\circ I}\to H^2$. It is easy to check on simple tensors of $\Hb{b}\otimes K_I$ that 
\[
\iota_{b\circ I} V=U(\iota_b\otimes 1_{K_I}),
\]	
so the equality extends by continuity to all $\Hb{b}\otimes K_I$. If $x\in \ker V$, it follows that $U(\iota_b\otimes 1_{K_I})x=0 $. But $U $ is unitary and $\iota_b\otimes 1_{K_I}$ is injective, whence $x=0$. So $V$ is an injective coisometry, that is, unitary.	
\end{proof}

We may now obtain the announced generalization of Theorem~\ref{thm:main}.

\begin{theorem}\label{thm:main with inner}
	Suppose $b$ is a noninner Schur function that can be analytically extended to a neighborhood of the unit disc. and $I$ is a nonconstant inner function. Define $q_j$  by~\eqref{eq:def of q_j},  $ \yu$ by~\eqref{eq:yu}, and $\Yu_I= \Span\{(y\circ I)h: y\in \yu, h\in K_I\}$.
	Then
	\begin{equation}\label{eq:main inner}
		\Hb{b\circ I}=(a\circ I)\Htwo
		\oplus	(1-b\circ I)\Yu_I
		\oplus
		\bigoplus_{j=1}^{N}(q_j\circ I )K_I.
	\end{equation}
	The three main summands are pairwise
	orthogonal in $\Hb{b\circ I}$, and the $N$ terms in the third summand are mutually
	orthogonal.  
\end{theorem}

\begin{proof}
	Starting with decomposition~\eqref{eq:main}, we first tensorize with $K_I$, obtaining
\[
\Hb{b}\otimes K_I=(a\Htwo\otimes K_I)
\oplus	((1-b)\yu\otimes K_I)
\oplus
\bigoplus_{j=1}^{N}(\C q_j \otimes K_I).
\]	
	We apply then the unitary operator $V$ and see how it acts on the three summands. 
	
	We know from Lemma~\ref{lem:Toeplitz} that  $T_{F/\overline{F}}$ is bounded below by~\eqref{eq:old equalities}. Therefore~\eqref{eq:norm for aH2} implies that
	 multiplication by $a$ is an invertible operator  from $H^2$ to $aH^2$ considered as a subspace of $\Hb{b}$. We have
	\[
	V(af\otimes h)=(a\circ I)(f\circ I)h=(a\circ I)U(f\otimes h),
	\]
	which can be extended to obtain that $V(a\Htwo\otimes K_I)=(a\circ I)H^2$.
	
	The other two terms are easy to identify directly. It is immediate from the definition of $V$
that
\[
V(\C q_j \otimes K_I)=(q_j\circ I)K_I,
\]	
	while,
	since $\yu$ is finite dimensional,  we also have
	\[
	V((1-b)\yu\otimes K_I)=(1-(b\circ I)) \Yu_I.
	\]
	This ends the proof of the theorem.
\end{proof}


\section{Some examples}\label{se:examples}

\begin{example}
	Theorem~\ref{thm:main} can be in particular applied to a rational Schur function, for which decompositions have already been obtained in the literature. To compare the results, let us start by noting that~\eqref{eq:about a and h}states that $a=a_1h$, where $a$ contains factors corresponding to the zeros of $a$ on $\T$, while $h$ is invertible. It follows from here that $aH^2=a_1H^2$, which allows us to use in the formulas that follow  $a_1H^2$ instead of $aH^2$. 
	
	Let us denote, for short,
	\begin{equation}\label{eq:E_1E_2}
		E_1= (1-b)\yu, \quad E_2=\bigoplus_{j=1}^{N}\mathbb{C}q_j.
	\end{equation}
	Then~\eqref{eq:main} can be written
	\begin{equation}\label{eq:main scalar short}
			\Hb{b}=a\Htwo
		\oplus_b	E_1\oplus_b E_2,
	\end{equation}
	and we have $\dim E_1=d$, $\dim E_2=N$.
	
	In~\cite{CR} one shows that
	\[
	\Hb{b}=a_1H^2 + \PP_{M-1}
	\]
	where, as above, $\PP_{M-1}$ denotes the polynomials of degree at most $M-1$, and the sum is algebraically direct. We have already noticed that $a_1H^2=aH^2$. On the other hand, the space $E_1\oplus E_2$ has dimension $d+N=M$, and~\eqref{eq:main scalar short} implies that it is also an algebraic complement for $a_1H^2$.
	
	Another decomposition is obtained in~\cite{FHR2}, where one identifies precisely the orthogonal complement of $a_1H^2$ in $\Hb{b}$. It is stated therein that 
	\[
	\Hb{b}=a_1 H^2\oplus Y,
	\]
	where
$Y$ is the space spanned by the functions $v_{j,\ell}$, with $1\le j\le s$ and $0\le \ell\le m_j-1$, which are the reproducing kernels in $\Hb{b}$ of the $\ell$th derivative of a function evaluated in the roots $ \mu_j $ of $ a $ on $ \T $ and $ m_j $ are their corresponding multiplicities.
	
	For $\zeta_j\in\T$, since $b(\zeta_1)=1$, we have
	\[
	v_{j,0}=\frac{1-b(z)}{1-\bar\zeta_j z}=\zeta_j q_j(z).
	\]
	Therefore $E_2=\Span\{ v_{\zeta_1, 0}, \dots, v_{\zeta_N, 0} \}$, and these vectors are orthogonal; this follows from~\eqref{eq:main}, or can easily be shown directly. It follows then that $E_1=Y\ominus E_2$. The reproducing kernels corresponding to higher derivatives are, however, not necessarily orthogonal.

Note that a similar decomposition is identified in~\cite{NSS}	
	
\end{example}

\begin{example}
	Concrete examples of decompositions of type~\eqref{eq:main inner} appear in~\cite{FHR2, LMN}.
	Theorem~1 of \cite{LMN} concerns $b(z)= z^n(1+z)/2$ for some $n\ge 1$.  We obtain $a(z)=(1-z)/2$ and $F(z)=1/P(z)$, where $P(z)=2\sum_{j=0}^{n-1}z^j+z^n$.
	 In this case $d=0$ and $N=1$, and $ q_1=\frac{1}{2F}=P/2 $.  If $I$ is a nonconstant inner function, then
	Theorem~\ref{thm:main with inner} yields
	\begin{equation}\label{eq:LMN1}\Hb{b\circ I}=
		\mathcal H\left(\frac{I^n(1+I)}2\right)
		=(1-I)H^2
		\ \oplus_{\mathcal H(b\circ I)}\ P(I)K_I,
	\end{equation}
	which is precisely~\cite[Theorem~1]{LMN}, with scalar multiples of the displayed
	summands suppressed.  
	
Another case discussed in~\cite{LMN} is $b(z)=\frac{z(1+z^2)}{2}$. We obtain then $a(z)=\frac{1-z^2}{2}$, $F(z)=\frac{1+z}{2+z+z^2}$, while in~\eqref{eq:factor}  $p(z)=1+z$, $g(z)=\frac{1}{2+z+z^2}$. We have $d=1$, $N=1$,  $q_1(z)=\frac{2+z+z^2}{2}$, and in order to identify all terms in~\eqref{eq:main} we need $T_{\bar F}g$. To compute it, note that 
\[
\begin{split}
	(\overline{F}g)(z)&=\frac{z(z+1)}{(2+z+z^2)(1+z+2z^2)}\\
	&=\frac{2-z}{4(2+z+z^2)} +\frac{2z-1}{4(1+z+2z^2)}.
\end{split}
\]
The first rational function is in $H^\infty$, while the second has both poles inside $\D$ and vanishes at $\infty$, whence its projection onto $H^2$ is zero. Therefore
\[
T_{\bar F}g(z)=P_+\overline{F}g=\frac{2-z}{4(2+z+z^2)},
\]
whence
\[
(1-b(z))T_{\bar F}g(z)=\frac{(1-z)(2-z)}{8}.
\]
Formula~\eqref{eq:main inner} becomes then (suppressing nonessential scalar factors)
\[
\mathcal H\left(\frac{I(1+I^2)}2\right)
=(1-I^2)H^2
\ \oplus_{\mathcal H(b\circ I)}\ (2+I+I^2)K_I
\ \oplus_{\mathcal H(b\circ I)}\ (2-I)(1-I)K_I.
\]
This recovers~\cite[Theorem 2]{LMN}; note that the supplementary condition $I(0)=0$ therein is not needed.

\end{example}

\begin{example}\label{ex:exp}
Here we will have an example of a Schur function that is entire. Take
\[
 b(z)=e^{z-1}.
\]
Then $b$ is nonrational and $b(\zeta)=1$ on $\T$ only at $\zeta=1$.
The Clark measure at $1$ has a single atom of mass $c_1=1$.
The outer mate has the form $a(z)=(1-z)r(z)$, with
$r,r^{-1}\in\Hinf$. Also
\[
 1-b(z)=(1-z)q(z),\qquad
 q(z)=\frac{1-e^{z-1}}{1-z},\qquad q,q^{-1}\in\Hinf.
\]
Thus $F=r/q$ is invertible in $\Hinf$ and $d=0$. Theorem~\ref{thm:main with inner}
gives, for every nonconstant inner $I$,
\begin{equation}\label{eq:exp}
   \Hb{e^{I-1}}
   =(a\circ I)\Htwo
     \oplus_{\Hb{e^{I-1}}}
      \left(\frac{1-e^{I-1}}{1-I}\right)K_I. 
\end{equation}
 
\end{example}

\section{Changing the Aleksandrov--Clark parameter}
\label{sec:changing-parameter}

For simplicity, the preceding results were formulated using the Clark measure at the parameter $1$.
This choice is not essential, and we will show in this section the analogous results obtained for other unimodular parameters.    Throughout this section,
$w\in\T$ and
\begin{equation}\label{eq:parameter-notation}
 b_w=\bar w b,\qquad 
 F_w=\frac{a}{1-\bar w b}.
\end{equation}
Note that $a$ remains the Pythagorean mate of $b_w$ and that
$\Hb{b_w\circ I}=\Hb{b\circ I}$ \emph{isometrically}, since the corresponding
reproducing kernels coincide.  Also $F_w$ is outer in $H^2$: the
usual argument for $F=a/(1-b)$ applies with $b_w$ in place of $b$.

As above, we denote  by $\mu_w^b$ the Clark measure determined by
\begin{equation}\label{eq:mu-w}
 \Re\frac{w+b(z)}{w-b(z)}
 =\int_\T \frac{1-|z|^2}{|\zeta-z|^2}\,d\mu_w^b(\zeta),
\end{equation}
and write
\begin{equation}\label{eq:mu-w-lebesgue}
 d\mu_w^b=|F_w|^2dm+d\nu_w,\qquad \nu_w\perp m.
\end{equation}

We  have analogues of the results in Section~\ref{se.preilm results}; namely, if $b$ is a noninner Schur function that can be extended in a neighborhood of the unit disc, $I$ is inner, nonconstant, and $w\in\T$ is fixed, then there exist distinct $\zeta_{1}^w,\dots,\zeta^w_{N_w}\in\T$
and $c_{j,w}>0$, such that
\begin{equation}\label{eq:parameter-assumptions}
	\mu_w^b=|F_w|^2m+\sum_{j=1}^{N_w}c_{j,w}\delta_{\zeta^w_{j}},
	\qquad
	F_w=p_wg_w,
\end{equation}
where
\[
p_w(z)=\prod_{\ell=1}^{d_w}(z-\lambda_{\ell,w}),
\quad |\lambda_{\ell,w}|=1,
\quad g_w,g_w^{-1}\in H^\infty.
\]

Finally, we obtain the following theorem analogous to Theorem~\ref{thm:main with inner}.

\begin{theorem}\label{thm:parameterized} 
Suppose $b$ is a noninner Schur function that can be extended in a neighborhood of $\D$,  $I$ is inner nonconstant, and $w\in\T$.
With the above notations, set
\[
 q_{j}^w(z)=\frac{1-\bar w b(z)}{\zeta_{j}^w-z},
\]
and define $ \yu_w= T_{\overline{F_w} g_w}\PP_{d_w-1} $, while $ \Yu_w $ is the space spanned by the products $ (y\circ I)k $, with $ y\in  \yu_w $ and $ k\in K_I $.
Then
\begin{equation}\label{eq:parameterized-decomp}
 \Hb{b\circ I}=(a\circ I)H^2\oplus_{\Hb{b\circ I}}
(1-\bar w b\circ I)\Yu_w
 \oplus_{\Hb{b\circ I}}
       \bigoplus_{j=1}^{N_w}(q_{j}^w\circ I)K_I.
\end{equation}
\end{theorem}

We have thus obtained different decompositions for different values of the parameter $w$. Note that in formula~\eqref{eq:parameterized-decomp} the first term $(a\circ I) H^2$ does not depend of $w\in\T$. The remaining terms give decompositions of its orthogonal in $\Hb{b\circ I}$ that depend on~$w$. Similarly as in Remark~\ref{re:counting zeros}, we have $ M=N_w+d_w $. So increasing $ d_w $ decreases $ N_w $, and vice versa. Note also that $N_w>0$ only for a finite number of $w\in\T$, namely the values of $ b $ in the roots of $ \rho $ defined by~\eqref{eq:def rho}.

The interesting situation here is of course $ M>0 $. Otherwise, if $ M=0 $, this means that $ a $ has no zeros on the unit circle.  So $ \| b \|<1 $,  $ \|b\circ I\|<1 $, whence $ \Hb{b\circ I}=H^2 $ (renormed). This is recaptured also from Theorem~\ref{thm:parameterized}: for any $ w\in\T $ we have then $ N_w=d_w=0 $, and so~\eqref{eq:parameterized-decomp} reduces to 
\[
\Hb{b\circ I}=(a\circ I)H^2.
\]
Since
  $ a $ and $ a\circ I $ are then invertible, the right hand side is indeed the whole of~$ H^2 $.

\section*{Acknowledgements}

The second author was financially supported by Hebei Normal University Graduate Student Funding, by Hebei Normal University School of Mathematical Sciences Graduate Study Abroad Funding and by the National Nature Science Foundation of China (12171138) and the '111 Center' (D26018).

ChatGPT-6.2 has been used in this paper, including generating ideas and performing calculations. The authors assume full responsibility for the content of the work and its final form.


\begin{thebibliography}{999}

\bibitem{Ar}
N.~Aronszajn,
\emph{Theory of reproducing kernels},
Trans. Amer. Math. Soc. \textbf{68} (1950), no.~3, 337--404.

\bibitem{CMR}
J.~A.~Cima, A.~L.~Matheson, and W.~T.~Ross,
\emph{The Cauchy Transform},
Mathematical Surveys and Monographs, vol.~125,
American Mathematical Society, Providence, RI, 2006.

\bibitem{CR}
C.~Costara and T.~Ransford,
\emph{Which de Branges--Rovnyak spaces are Dirichlet spaces (and vice versa)?},
J. Funct. Anal. \textbf{265} (2013), no.~12, 3204--3218.

\bibitem{Cow}
C.~C.~Cowen,
\emph{On equivalence of Toeplitz operators},
J. Operator Theory \textbf{7} (1982), no.~1, 167--172.

\bibitem{DR}
K.~de Leeuw and W.~Rudin,
\emph{Extreme points and extremum problems in $H^1$},
Pacific J. Math. \textbf{8} (1958), no.~3, 467--485.

\bibitem{FHR}
E.~Fricain, A.~Hartmann, and W.~T.~Ross,
\emph{Range spaces of co-analytic Toeplitz operators},
Canad. J. Math. \textbf{70} (2018), no.~6, 1261--1283.

\bibitem{FHR2}
E.~Fricain, A.~Hartmann, and W.~T.~Ross,
\emph{Concrete examples of $\mathcal{H}(b)$ spaces},
Comput. Methods Funct. Theory \textbf{16} (2016), no.~2, 287--306.

\bibitem{FM}
E.~Fricain and J.~Mashreghi,
\emph{The Theory of $H(b)$ Spaces}, vols.~1 and~2,
New Mathematical Monographs, vols.~20 and~21,
Cambridge University Press, Cambridge, 2016.

\bibitem{Ka}
Y.~Katznelson,
\emph{An Introduction to Harmonic Analysis}, 3rd ed.,
Cambridge Mathematical Library, Cambridge University Press, Cambridge, 2004.

\bibitem{LMN}
B.~\L{}anucha, M.~Michalska, and M.~Nowak,
\emph{Decompositions of de Branges--Rovnyak spaces},
preprint, \href{https://arxiv.org/abs/2503.18819v2}{arXiv:2503.18819v2}
[math.FA], 2025.

\bibitem{Nordgren}
E.~A.~Nordgren,
\emph{Composition operators},
Canad. J. Math. \textbf{20} (1968), 442--449,
Lemma~1, p.~442.

\bibitem{NSS}
M.~T.~Nowak, P.~Sobolewski, and A.~So\l{}tysiak,
\emph{The orthogonal complement of $\mathcal{M}(a)$ in $\mathcal{H}(b)$},
Studia Math. \textbf{260} (2021), no.~3, 327--340.

\bibitem{Sabook}
D.~Sarason,
\emph{Sub-Hardy Hilbert Spaces in the Unit Disk},
University of Arkansas Lecture Notes in the Mathematical Sciences, vol.~10,
Wiley-Interscience, New York, 1994.

\bibitem{STZ}
E.~Strouse, D.~Timotin, and M.~Zarrabi,
\emph{Unitary equivalence to truncated Toeplitz operators},
Indiana Univ. Math. J. \textbf{61} (2012), no.~2, 525--538.

\end{thebibliography}
\end{document}